\documentclass[11pt,leqno,oneside,letterpaper]{amsart}

\usepackage[T1]{fontenc}
\usepackage[utf8]{inputenc}
\usepackage{lmodern}
\usepackage{eulervm}
\usepackage{amsmath,amssymb,amsthm,mathtools}
\usepackage[margin=1.15in]{geometry}
\usepackage{booktabs,array}
\usepackage{enumitem}
\usepackage{xurl}
\usepackage[colorlinks,linkcolor=blue,citecolor=blue,urlcolor=blue]{hyperref}
\usepackage[nameinlink,noabbrev,capitalise]{cleveref}
\usepackage{orcidlink}

\setlist{leftmargin=*,itemsep=3pt,topsep=5pt}
\newtheorem{theorem}{Theorem}[section]
\newtheorem{proposition}[theorem]{Proposition}
\newtheorem{lemma}[theorem]{Lemma}
\newtheorem{corollary}[theorem]{Corollary}
\numberwithin{equation}{section}
\newcommand{\Z}{\mathbb Z}
\newcommand{\Q}{\mathbb Q}
\newcommand{\OK}{\mathcal O_K}
\newcommand{\Oquart}{\mathcal O_E}
\newcommand{\OH}{\mathcal O_H}
\newcommand{\Nm}{\operatorname{N}}
\newcommand{\Tr}{\operatorname{Tr}}
\newcommand{\disc}{\operatorname{disc}}
\newcommand{\Gal}{\operatorname{Gal}}
\newcommand{\ord}{\operatorname{ord}}
\newcommand{\abs}[1]{\lvert#1\rvert}
\newcommand{\fe}{\mathfrak f_E}
\newcommand{\pp}{\mathfrak p}
\newcommand{\rep}{\mathcal R}
\newcommand{\sol}{\mathcal S}
\newcommand{\jac}[2]{\left(\frac{#1}{#2}\right)}

\title[Monogenic cyclic quartic fields]{Monogenic cyclic quartic fields containing $\Q(\sqrt5)$}
\author[J.~Lu]{Junyu Lu\,\orcidlink{0009-0001-4973-3198}}
\address{Department of Mathematics, Yang-En University, Quanzhou, Fujian, China, 362014}
\email{jy.lu@outlook.com}
\date{}
\hypersetup{pdftitle={Monogenic cyclic quartic fields containing Q(sqrt 5)},pdfauthor={Junyu Lu}}

\begin{document}
\begin{abstract}
    Marie-Nicole Gras listed seven totally real monogenic cyclic quartic fields containing $\Q(\sqrt5)$ and asked whether there are infinitely many such fields. We prove that her list is complete and determine all generators of power integral bases in these fields up to Galois conjugacy, sign and integral translation. Let $L_n$ and $F_n$ denote the Lucas and Fibonacci numbers. We find exactly seventeen triples $(j,r,s)$ with $j,r$ positive integers, $r$ odd and $s=\pm1$ for which $L_jF_r+2sF_j$ is a square. The conductor condition selects eleven of these triples, one for each class of generators. The proof uses Hilbert reciprocity to establish a periodicity theorem for Jacobi symbols whose moduli depend on the indices. For each $p\in\{13,53,101,2213\}$, we also prove that there is exactly one monogenic cyclic quartic field containing $\Q(\sqrt p)$, up to isomorphism. For each fixed prime $p$, we deduce finiteness from the $abc$ inequality over a fixed number field and the Subspace Theorem.
\end{abstract}
\maketitle

\section{Introduction}\label{sec:intro}

A number field $E$ is \emph{monogenic} if its ring of integers $\Oquart$ is of the form $\Z[\theta]$ for some $\theta\in\Oquart$. We call $\theta$ a \emph{generator of a power integral basis} of $E$, or a \emph{power-basis generator} for short. A cyclic quartic extension $E/\Q$ has a unique quadratic subfield $K$. For a fixed quadratic field $K$, we ask how many totally real monogenic cyclic quartic fields contain $K$, up to isomorphism. We write $\fe$ for the conductor of $E$, the least positive integer $f$ such that $E\subseteq\Q(\zeta_f)$, where $\zeta_f$ is a primitive $f$-th root of unity.

For $K=\Q(\sqrt5)$, Gras~\cite[\S\S6--7]{GrasQuartic1981} listed seven totally real monogenic cyclic quartic fields containing $K$. The largest of their conductors is $6820$. She ruled out any further examples with $6820<\fe<8\cdot10^{66}$, but left the finiteness problem open. We prove that Gras's list is complete and determine the power-basis generators of the seven fields. We regard two such generators $\theta_1,\theta_2$ of $E$ as equivalent if $\theta_2=\pm\sigma(\theta_1)+n$ for some $\sigma\in\Gal(E/\Q)$ and $n\in\Z$.

\begin{theorem}\label{thm:fields}
    Up to isomorphism, there are exactly seven totally real monogenic cyclic quartic fields with quadratic subfield $\Q(\sqrt5)$. Their conductors are \(15,20,35,55,235,995,6820\). The numbers of equivalence classes of power-basis generators in these fields are $3,3,1,1,1,1,1$, respectively.
\end{theorem}

To see how the two parts of \cref{thm:fields} are related, we write $F_n,L_n$ for the Fibonacci and Lucas numbers, respectively. Take $(F_0,F_1)=(0,1)$ and $(L_0,L_1)=(2,1)$ and use the recurrences $F_{n+2}=F_{n+1}+F_n$ and $L_{n+2}=L_{n+1}+L_n$ for all $n\in\Z$.

By Gras~\cite[\S6]{GrasQuartic1981}, every totally real monogenic cyclic quartic field $E$ containing $\Q(\sqrt5)$ has conductor $\fe=5L_j$ for some $j>0$. For this $j$, $$V(j,r,s)=L_jF_r+2sF_j$$ is a square for some odd $r>0$ and $s=\pm1$. 

\begin{theorem}\label{thm:squares}
    Suppose that $j,r$ are positive integers, $r$ is odd, and $s=\pm1$. Then the equation
    \begin{equation}\label{eq:square}
        z^2=L_jF_r+2sF_j
    \end{equation}
    admits an integer solution $z$ if and only if $(j,r,s)$ is one of the seventeen triples in \cref{tab:solutions}.
\end{theorem}

\begin{table}[htbp]
    \centering
    \begin{tabular}{r@{\qquad}l@{\qquad}r}
        \toprule
        $j$ & $(r,s,\abs z)$                    & $\fe$ \\
        \midrule
        1   & $(3,-1,0),\ (3,1,2),\ (9,1,6)$    & ---   \\
        2   & $(1,-1,1),\ (3,-1,2),\ (9,-1,10)$ & 15    \\
        3   & $(1,-1,0),\ (3,-1,2),\ (5,-1,4)$  & 20    \\
        4   & $(1,-1,1)$                        & 35    \\
        5   & $(1,-1,1)$                        & 55    \\
        8   & $(11,1,65)$                       & 235   \\
        9   & $(1,1,12)$                        & ---   \\
        11  & $(3,1,24)$                        & 995   \\
        12  & $(9,1,106)$                       & ---   \\
        13  & $(3,-1,24)$                       & ---   \\
        15  & $(1,-1,12)$                       & 6820  \\
        \bottomrule
    \end{tabular}
    \par\medskip
    \caption{Solutions of \eqref{eq:square} up to the sign of $z$. A dash means that $L_j$ fails the conductor condition in \cref{thm:correspondence}.}\label{tab:solutions}
\end{table}

The conductor condition in \cref{thm:correspondence} selects the rows of \cref{tab:solutions} that give fields. In each such row the pairs $(r,s)$ correspond bijectively to the classes of generators. For example, $L_2=3$ and $V(2,r,-1)=3F_r-2$ is a square for $r=1,3,9$, giving the three classes at conductor $15$. In all, eleven triples give the seven fields in \cref{thm:fields}.

Earlier work settles several cases of \cref{thm:squares} with one index fixed. For $r=1,3$, Cohn's classification of the square Fibonacci numbers~\cite[Theorem~3]{CohnFibonacci1964} applies since $V(j,1,s)=F_{j+3s}$ and $V(j,3,s)=4F_{j+s}$. Here we use $F_{-2}=-1$, $F_{-1}=1$ and $F_0=0$.

For $j=1$, we have $z^2=F_r+sF_3$. Since $r$ and $3$ are odd, Luca and Patel~\cite[Theorem~1]{LucaPatel2018} give $r\le36$ when $z\ne0$, while $z=0$ forces $r=3$. Checking the odd indices in this range gives the first row of \cref{tab:solutions}. For $2\le j\le5$, the corresponding rows follow from \cref{thm:correspondence} and the lists of Ga\'al, Peth\H{o} and Pohst~\cite[\S10]{GaalPethoPohst1991II}, as we explain in \cref{sec:seven-fields}. For $j=3$, we also have $(z/2)^2=F_r+s$, treated by Bugeaud, Luca, Mignotte and Siksek~\cite[Theorem~2]{BugeaudLucaMignotteSiksek2008}.

To prove \cref{thm:squares} with both indices free, we use moduli that depend on $j$ and $r$. The same method applies to other quadratic subfields.

\begin{theorem}\label{thm:primes}
    For each $p\in\{13,53,101,2213\}$, there is, up to isomorphism, exactly one monogenic cyclic quartic field $E$ with quadratic subfield $\Q(\sqrt p)$. It is totally real and has one equivalence class of power-basis generators. Its conductor is given in the following table.
    \[
        \begin{array}{c|rrrr}
            p   & 13 & 53  & 101  & 2213   \\ \hline
            \fe & 39 & 371 & 2020 & 104011
        \end{array}
    \]
\end{theorem}

If a totally real monogenic cyclic quartic field contains $\Q(\sqrt p)$ for an odd prime $p$, then $p\equiv5\pmod8$ by \cref{sec:reduction}. Even for a fixed $p$, monogeneity can depend on the conductor. For $p=61$, Gras~\cite[\S5]{GrasQuartic1981} rules out monogeneity at conductor $61\cdot39$. At conductor $61\cdot1523$, the computations accompanying Voutier's paper~\cite[\S2]{VoutierQuartic2025} give a solution of Gras's index equations~\cite[(1)]{GrasQuartic1981}.

For each of the four primes in \cref{thm:primes}, we prove uniqueness without any restriction on the conductor. The fields themselves are already known. Gras~\cite[\S7]{GrasQuartic1981} lists the first three, and Motoda, Nakahara, Shah and Uehara~\cite[Example~4.2]{MotodaEtAl2009} give the fourth. The three fields of odd conductor belong to the families constructed by Nakahara~\cite[\S3]{Nakahara1982} and recovered by Gras~\cite[\S2]{GrasQuartic1981}. The field of conductor $2020$ belongs to a family of Voutier~\cite[\S4]{VoutierQuartic2025}.

For each prime in \cref{thm:primes} there is only one possible conductor, whereas \cref{thm:fields} gives seven distinct conductors for totally real monogenic cyclic quartic fields containing $\Q(\sqrt5)$. For an arbitrary fixed prime we prove finiteness.

\begin{theorem}\label{thm:finite}
    For each fixed prime $p$, there are only finitely many monogenic cyclic quartic fields with quadratic subfield $\mathbb{Q}(\sqrt{p})$, up to isomorphism.
\end{theorem}

The quadratic subfield $K$ of a cyclic quartic field $E$ is real, since complex conjugation belongs to the unique subgroup $\Gal(E/K)$ of order two. Of the two totally imaginary monogenic cyclic quartic fields classified by Gras~\cite[\S3]{GrasQuartic1981}, one is $\Q(\zeta_5)$ and the other has quadratic subfield $\Q(\sqrt2)$. Thus there are exactly eight monogenic cyclic quartic fields containing $\Q(\sqrt5)$, the seven totally real fields of \cref{thm:fields} and the totally imaginary field $\Q(\zeta_5)$.

\subsection*{Organisation of the paper}

In \cref{sec:reduction} we relate classes of power-basis generators to solutions of a square equation subject to a conductor condition. In \crefrange{sec:residues}{sec:solutions} we solve the Fibonacci--Lucas equation using a congruence sieve, Hilbert reciprocity and a factorisation involving the indices $(j+r)/2$ and $(j-r)/2$. In \cref{sec:four} we apply the method to four further quadratic subfields. The proof of \cref{thm:finite} in \cref{sec:finiteness} uses only \cref{sec:reduction} from the preceding sections.

\section{Power integral bases and quadratic units}\label{sec:reduction}

Ga\'al and Nyul~\cite[\S3]{GaalNyul2001} give an algorithm for determining all monogenic dihedral quartic fields of mixed signature containing a given real quadratic field. In the cyclic case, we describe the classes of power-basis generators using two powers of a fundamental unit of the quadratic subfield.

Let $K$ be a real quadratic field of discriminant $m$. Fix the integral basis $\{1,\omega\}$ of $\OK$, where $\omega=(1+\sqrt m)/2$ if $m$ is odd and $\omega=\sqrt m/2$ otherwise. In particular, $\omega-\omega'=\sqrt m$, where a prime here denotes conjugation in $K$.

We recall some restrictions on $K$. Suppose that $E$ is a totally real monogenic cyclic quartic field with quadratic subfield $K$. The nontrivial quadratic character of $E/\Q$ has conductor $m$, and the two characters of order four have conductor $\fe$. Thus $\fe=mg$ for some positive integer $g$, and the conductor--discriminant formula gives $\disc E=m\fe^2$. By Gras~\cite[\S\S1--2 and \S4]{GrasQuartic1981}, monogeneity implies that the fundamental unit $u>1$ of $K$ has norm $-1$ and that $m\not\equiv1\pmod8$. Set
\[
    u=\frac{A+B\sqrt m}{2},
\]
where $A,B$ are positive integers and $A^2+4=mB^2$. We write $v_2$ for the $2$-adic valuation, with $v_2(2)=1$ and $v_2(0)=+\infty$. Then either $m\equiv5\pmod8$ or $v_2(m)=3$. Indeed, if $v_2(m)=2$, then $m/4\equiv3\pmod4$ and $(A/2)^2+1=(m/4)B^2$ is impossible modulo 4.

We shall use the norm equation to identify the fundamental unit. Each positive integral solution of $A^2+4=mB^2$ gives a unit $(A+B\sqrt m)/2>1$ of norm $-1$, since it is a root of $\mathsf X^2-A\mathsf X-1$. Whenever a unit of norm $-1$ exists, the fundamental unit also has norm $-1$ and is the least such unit greater than one. It corresponds to the least positive $B$, since $B\sqrt m=u+u^{-1}$ increases strictly with $u>1$.

For the rest of this section, fix $K$ and $u$ subject to these restrictions. For $n\in\Z$, write $u^n=(G_n+C_n\sqrt m)/2$, where $G_n$ is the trace of $u^n$ and $C_n$ is its coefficient of $\omega$ in the basis $\{1,\omega\}$. Since $u'=-u^{-1}$, we have
\begin{equation}\label{eq:binet}
    G_n=u^n+(-1)^n u^{-n},\qquad
    C_n=(u^n-(-1)^n u^{-n})/\sqrt m.
\end{equation}
The relation $u^2=Au+1$ gives $G_{n+2}=AG_{n+1}+G_n$ and the same recurrence for $C_n$. The initial pairs are $(2,A)$ and $(0,B)$, respectively. Define $f_0=0$, $f_1=1$ and $f_{n+2}=Af_{n+1}+f_n$ for $n\in\Z$. The initial values give $C_n=Bf_n$. The recurrence also gives $u^n=f_{n-1}+f_nu$. Taking norms in $u^n=(G_n+C_n\sqrt m)/2$ and traces in $u^n=f_{n-1}+f_nu$, we obtain
\begin{equation}\label{eq:pell}
    G_n^2-mC_n^2=4(-1)^n,\qquad G_n=2f_{n+1}-Af_n .
\end{equation}

Gras~\cite[\S2 and \S4]{GrasQuartic1981} gives simultaneous index equations and derives a necessary square condition from the odd powers of $u$. Starting from a relative integral basis, Ga\'al, Peth\H{o} and Pohst~\cite[Proposition~1]{GaalPethoPohst1991I} show that the index form equation is equivalent to a system consisting of a quadratic equation and a quartic equation. They give an algorithm for solving the index form equation in a fixed totally real cyclic quartic field~\cite[\S\S3--7]{GaalPethoPohst1991II}. For the odd-conductor fields considered by Motoda, Nakahara, Shah and Uehara, compare their quadratic unit criterion~\cite[Theorem~3.6]{MotodaEtAl2009}. Here we fix $K$ and let the quartic field vary. We give both the conductor condition and a representative of each class of generators.

For $j,r\in\Z$ and $s=\pm1$, write $V_K(j,r,s)=G_jC_r+2sC_j$. When $K=\Q(\sqrt5)$, we have $G_n=L_n$ and $C_n=F_n$, so $V_K(j,r,s)$ reduces to $V(j,r,s)$ from the introduction.

\begin{theorem}\label{thm:correspondence}
    Let $K$ be a real quadratic field of discriminant $m$. Suppose that the fundamental unit $u>1$ of $K$ has norm $-1$ and that either $m\equiv5\pmod8$ or $v_2(m)=3$. Take one representative of each isomorphism class of totally real cyclic quartic fields with quadratic subfield $K$. The equivalence classes of power-basis generators in these fields, taken together, correspond bijectively to the triples $(j,r,s)$ with $j,r$ positive integers, $r$ odd and $s=\pm1$ that satisfy the following two conditions. First, the equation
    \begin{equation}\label{eq:necessary}
        z^2=V_K(j,r,s)
    \end{equation}
    has an integer solution $z$. Second, $g=G_j$ satisfies the following conductor condition, where $g_0$ denotes the odd part of $g$.
    \begin{enumerate}[label=\textup{(\roman*)}]
        \item If $m\equiv5\pmod8$, then $g_0$ is squarefree and either $g=g_0\equiv3\pmod4$ or $g=4g_0$ with $g_0\equiv1\pmod4$.
        \item If $v_2(m)=3$, then $g=2g_0$ with $g_0$ squarefree.
    \end{enumerate}
    The corresponding field is $E=K(\lambda)$ of conductor $mg$, where $\lambda^2=D=gu\sqrt m$.

    For each such triple, choose $z\ge0$ satisfying \eqref{eq:necessary}. A representative of the corresponding equivalence class is
    \begin{equation}\label{eq:generator}
        \theta=\frac{x+z\omega+u^{(r-1)/2}\lambda}{2}.
    \end{equation}
    Here $x=0$ for even $g$. For odd $g$, take $x\in\{0,1\}$ determined by
    \begin{equation}\label{eq:parity}
        x+z\omega\equiv u^{(r-3)/2}\pmod{2\OK}.
    \end{equation}
\end{theorem}

We prove \cref{thm:correspondence} in \cref{sec:absolute-index}.

\subsection{A relative integral basis}

Spearman and Williams~\cite[Theorems~2--3]{SpearmanWilliams1988} give a criterion for the existence of a relative integral basis and construct such a basis when one exists. For the radicands in \cref{thm:correspondence}, we can check the conductor condition directly.

Take $g=G_j$ with $j\ge0$ and set $E=K(\lambda)$, where $\lambda^2=D=gu\sqrt m$. The radicand is totally positive and has nonsquare norm $mg^2$. Since $(gu\sqrt m)'=gu^{-1}\sqrt m$, conjugation in $K$ extends to an automorphism $\sigma$ of $E$ with $\sigma\lambda=\lambda/u$. Then $\sigma^2\lambda=-\lambda$, so $E$ is totally real and cyclic of degree four.

For odd $m$, we shall use the congruence
\begin{equation}\label{eq:dyadic-unit}
    u^3\sqrt m\equiv-1\pmod{4\OK}.
\end{equation}
Indeed, $\OK/2\OK=\mathbb F_4$, so $u^3\in1+2\OK\subseteq\Z[\sqrt m]$. Write $u^3=U+V\sqrt m$ with $U,V$ positive integers. Reducing $U^2+1=mV^2$ modulo eight gives $V$ odd and $U\equiv2\pmod4$. Each prime divisor of $V$ is $1\bmod4$, since $-1$ is a square modulo that prime. Thus $V\equiv1\pmod4$, and \eqref{eq:dyadic-unit} follows from $\sqrt m=2\omega-1$.

Write $e\in\{0,1\}$ for the residue of $g$ modulo two. We claim that for $T\in\OK$, the set
\begin{equation}\label{eq:relative-basis}
    \left\{1,\frac{T+u\lambda}{2}\right\}
\end{equation}
is a relative integral basis precisely when $T\equiv e\pmod{2\OK}$ and $g$ satisfies the conductor condition of \cref{thm:correspondence}.

The discriminant of \eqref{eq:relative-basis} is $gu^3\sqrt m$. At an odd prime of $K$, a discriminant exponent of at most one gives maximality by the index formula. If the exponent is at least two and $\pi$ is a local uniformiser, then $u\lambda/\pi$ is integral locally, since its square is. Its coefficient of $(T+u\lambda)/2$ is $2/\pi$, so it lies outside the local order. Since $m$ is a quadratic discriminant and $\gcd(g,m)$ has no odd prime divisor by \eqref{eq:pell}, maximality away from two is equivalent to $g_0$ being squarefree.

Taking the relative norm, we see that the second element of \eqref{eq:relative-basis} is integral precisely when $T^2\equiv gu^3\sqrt m\pmod{4\OK}$. Suppose first that $m$ is odd. By \eqref{eq:dyadic-unit}, reduction modulo two forces $T\equiv e\pmod{2\OK}$, whence $T^2\equiv e\pmod{4\OK}$. The remaining condition is $g\equiv-e\pmod4$. For odd $g$, the discriminant is then a unit at two.

For even $g$, we now have $g=4g_0$, since $8\mid g$ would give $-m(C_j/2)^2\equiv\pm1\pmod8$ by \eqref{eq:pell}. Since $T$ is even, \eqref{eq:relative-basis} spans $\OK[\beta]$ with $\beta=u\lambda/2$. If $\OK[\beta]$ is not maximal at two, then $\Oquart/\OK[\beta]$ has even order. An element of order two is represented by $(a+b\beta)/2$ with $a,b\in\OK$ not both in $2\OK$. Taking the relative norm of this representative gives $a^2\equiv b^2\beta^2\equiv-g_0b^2\pmod{4\OK}$. Thus $a\equiv b\not\equiv0\pmod{2\OK}$, so $a^2\equiv b^2\pmod{4\OK}$ and $g_0\equiv3\pmod4$. Conversely, if $g_0\equiv3\pmod4$, $(1+\beta)/2$ is integral and lies outside $\OK[\beta]$. Hence maximality at two is equivalent to $g_0\equiv1\pmod4$.

Finally, if $v_2(m)=3$, then $v_2(g)=1$ by \eqref{eq:pell}. For the integer-normalised valuation at the prime of $K$ above two, $2$ and $gu^3\sqrt m$ have values $2$ and $5$, respectively. Thus integrality is equivalent to $T\in2\OK$, and $(u\lambda/2)^2$ has valuation one, so $u\lambda/2$ generates the maximal order locally by Eisenstein's criterion. This proves the claim. When \eqref{eq:relative-basis} is a relative integral basis, its discriminant has norm $mg^2$, so $\disc E=m^3g^2$ and $\fe=mg$.

\subsection{The absolute index}\label{sec:absolute-index}

\begin{proof}[Proof of \cref{thm:correspondence}]
    Fix a totally real cyclic quartic field $E$ with quadratic subfield $K$ and conductor $mg$. Choose a generator $\sigma$ of $\Gal(E/\Q)$ and set $\tau=\sigma^2$. If $\Z[\theta]=\Oquart$, then $\{1,\theta\}$ is a relative integral basis, since $\OK[\theta]=\Oquart$ and $\theta$ is quadratic over $K$.

    We first compute the absolute index for any relative integral basis $\{1,\theta\}$. Write $T_\theta=\theta+\tau\theta=x+z\omega$ with $x,z\in\Z$, and set $\delta=\theta-\tau\theta$ and $D_\theta=\delta^2$. Since $\{1,\sigma\theta\}$ is also a relative integral basis, $(D_\theta')=(D_\theta)$. This relative discriminant ideal has norm $\disc E/m^2=mg^2$. Thus $(D_\theta)^2=(D_\theta D_\theta')=(mg^2)$, so $D_\theta/(g\sqrt m)$ is a unit. Since $D_\theta$ is totally positive, this unit is positive at the chosen embedding and negative at the other. Hence
    \[
        D_\theta=gu^r\sqrt m
    \]
    for some odd $r\in\Z$. Replacing $\theta$ by $\sigma\theta$ changes $r$ to $-r$, so we may take $r>0$. Now $\lambda=u^{-(r-1)/2}\delta$ satisfies $\lambda^2=gu\sqrt m$ and $E=K(\lambda)$.

    Set $y=(z^2-gC_r)/2\in\Q$. The minimal polynomial $P_\theta$ over $K$ has roots $(T_\theta\pm\delta)/2$. Applying $\sigma$ to its coefficients gives $P_\theta^\sigma$. We have $T_\theta-T_\theta'=z\sqrt m$, $\Tr_{K/\Q}D_\theta=mgC_r$ and $\Nm_{K/\Q}D_\theta=mg^2$. Multiplying the four differences between roots of $P_\theta$ and $P_\theta^\sigma$ gives
    \[
        16\operatorname{Res}(P_\theta,P_\theta^\sigma)
        =\bigl((T_\theta-T_\theta')^2-\Tr_{K/\Q}D_\theta\bigr)^2-4\Nm_{K/\Q}D_\theta
        =4m(my^2-g^2).
    \]
    Since $K$ is the only quadratic subfield of $E$ and $\theta\notin K$, the minimal polynomial over $\Q$ is $P_\theta P_\theta^\sigma$. Dividing its discriminant $mg^2\operatorname{Res}(P_\theta,P_\theta^\sigma)^2$ by $m^3g^2$ and taking square roots gives
    \begin{equation}\label{eq:absolute-index}
        [\Oquart:\Z[\theta]]=\frac{\abs{g^2-my^2}}4.
    \end{equation}
    Thus the index is one precisely when $(g+y\sqrt m)/2$ has norm $\pm1$. Its trace $g$ is integral, so this is equivalent to $(g+y\sqrt m)/2\in\OK^\times$. The units of positive trace are $u^j$ and $(u^j)'$ for $j\ge0$. Hence at index one, we have $g=G_j$ and $y=sC_j$ for some $s=\pm1$, giving \eqref{eq:necessary}.

    Write $t=(r-3)/2$. Multiplying $\theta$ by $u^{-t}$ gives the second element of \eqref{eq:relative-basis} with $T=u^{-t}T_\theta$. Since $\{1,u^{-t}\theta\}$ is still a relative integral basis, $g$ satisfies the conductor condition. If $j=0$, then $g=2$, forcing $m$ even. In this case $A$ is even and $B$ odd by $A^2+4=mB^2$, so $C_r$ is odd by the recurrence. Thus $z^2=2C_r$ is impossible modulo four.

    Conversely, take a triple as in the theorem. Set $g=G_j$ and $t=(r-3)/2$, and form $E=K(\lambda)$ with $\lambda^2=gu\sqrt m$. For even $g$, \eqref{eq:necessary} gives $z$ even and we take $x=0$. For odd $g$, it gives $z\equiv C_r\pmod2$. In this case $u^r=(u^t)^2$ in $\OK/2\OK=\mathbb F_4$, where squaring preserves the coefficient of $\omega$ since $\omega^2\equiv\omega+1$. Thus \eqref{eq:parity} determines $x$ uniquely. In either case $T=u^{-t}(x+z\omega)\equiv e\pmod{2\OK}$. For $\theta$ in \eqref{eq:generator}, the relative integral basis \eqref{eq:relative-basis} is then $\{1,u^{-t}\theta\}$, so $\{1,\theta\}$ is also a relative integral basis. Since $y=sC_j$, \eqref{eq:absolute-index} and \eqref{eq:pell} give absolute index one.

    For fixed $K$, the conductor determines $g$, hence $E=K(\lambda)$ with $\lambda^2=gu\sqrt m$. It also determines $j$, since $G_j$ increases strictly for $j\ge1$. Conjugation by $\sigma$ reverses the exponent in $D_\theta$ and negates $z$, since $\omega'=\Tr_{K/\Q}(\omega)-\omega$. Thus the absolute value $r$ of the exponent and the square $z^2$ are invariant under conjugation, sign and integral translation, and \eqref{eq:necessary} determines $s$ since $C_j>0$. Conversely, after making the exponent positive, change the sign to make $z\ge0$ and apply $\tau$ if needed to arrange $\delta=u^{(r-1)/2}\lambda$ for the chosen $\lambda$. The resulting generator has the same $\delta$ and $z$ as \eqref{eq:generator}, so their difference is a rational algebraic integer. This proves the bijection, including $z=0$.

    Consider now the classes of generators modulo sign and integral translation alone. The involution $\tau$ fixes the class of $\theta$ precisely when $z=0$, since $\tau\theta=T_\theta-\theta$ and $\theta\notin K$. Neither $\sigma$ nor $\sigma^{-1}$ fixes the class, since each reverses the nonzero exponent in $D_\theta$. Thus the orbit has length two if $z=0$ and length four otherwise.
\end{proof}

For fixed $K$, the conductor $mG_j$ determines the totally real monogenic cyclic quartic field. When $K=\Q(\sqrt p)$ with $p$ prime, we prove in \cref{sec:finiteness} that \eqref{eq:necessary} admits only finitely many triples $(j,r,s)$ with $j,r>0$, $r$ odd and $s=\pm1$, even without the conductor condition.

\subsection{The seven fields}\label{sec:seven-fields}

We now take $K=\Q(\sqrt5)$. Since $A=B=1$ satisfies the norm equation, the fundamental unit is $u=\phi=(1+\sqrt5)/2$. We have $G_n=L_n$ and $C_n=F_n$, so \eqref{eq:necessary} becomes \eqref{eq:square}.

\begin{proof}[Proof of \cref{thm:fields}]
    By \cref{thm:correspondence,thm:squares}, it remains to check the conductor condition for $g=L_j$ in \cref{tab:solutions}. The indices $1,12,13$ give $g=1,322,521$, respectively. None satisfies condition (i) of \cref{thm:correspondence}. For $j=9$, we have $g=76=4\cdot19$ and $19\equiv3\pmod4$. The remaining values of $g$ are
    \[
        3,\quad 4,\quad 7,\quad 11,\quad 47,\quad 199,\quad 1364=4\cdot11\cdot31.
    \]
    All seven satisfy (i). Multiplying by 5 gives the conductors in the theorem. There are three triples each for $g=3,4$ and one for each of the other five values. By the bijection, these are the numbers of classes.
\end{proof}

To obtain the generators from \cref{tab:solutions}, take $z\ge0$ in \eqref{eq:generator}. For even $g$ we take $x=0$. For odd $g$, since $\phi^3\equiv1\pmod{2\OK}$, we may replace $\phi^{(r-3)/2}$ by $\phi^{(r+3)/2}$ in \eqref{eq:parity}. Using $\phi^n=F_{n-1}+F_n\phi$ and comparing constant coefficients gives $x\equiv F_{(r+1)/2}\pmod2$. Thus in both cases we take $x\in\{0,1\}$ with $x\equiv gF_{(r+1)/2}\pmod2$.

For conductor $235$, we have $L_8F_{11}+2F_8=47\cdot89+42=65^2$ and $F_6=8$, so $x=0$. Thus $(65\phi+\phi^5\lambda)/2$, with $\lambda^2=47(2+\phi)$, represents the unique class of generators.

For the first four conductors in \cref{thm:fields}, Ga\'al, Peth\H{o} and Pohst~\cite[\S10]{GaalPethoPohst1991II} list $12,10,4,4$ classes of generators up to sign and integral translation. See also Ga\'al~\cite[\S16.5.3]{Gaal2019}. By the proof of \cref{thm:correspondence}, each triple in the rows $2\le j\le5$ of \cref{tab:solutions} gives a distinct Galois orbit of these classes. Its length is four for $z\ne0$ and two for $z=0$. Thus the $3,3,1,1$ orbits in these rows account for all $12,10,4,4$ classes, respectively. The ten classes at conductor $20$ form orbits of lengths $2,4,4$. The orbit of length two corresponds to the entry $(j,r,s)=(3,1,-1)$ in \cref{tab:solutions}, whose generator in \eqref{eq:generator} has relative trace zero.

\section{Simultaneous congruences for the two indices}\label{sec:residues}

We begin the proof of \cref{thm:squares} with $K=\Q(\sqrt5)$. To allow for changes of sign in the indices, we write $V(j,r,s)=V_K(j,r,s)=L_jF_r+2sF_j$ for all $j,r\in\Z$ and $s=\pm1$.

Gras~\cite[\S6]{GrasQuartic1981} writes $u_n$ for our $F_n$. The initial value $u_0=1$ printed there should read $u_0=0$. Indeed, both the entry $u_2=1$ in her Table~2 and the identity $u_{2n-1}=u_n^2+u_{n-1}^2$ at $n=1$ in the proof of Proposition~5 require this correction.

\subsection{Congruences modulo 480 and 6240}

Gras used periodicity to restrict $j$ modulo 480. We restrict both indices by testing whether $V(j,r,s)$ is a square modulo each $N$ in \cref{tab:moduli}. For example, when $j\equiv8\pmod{480}$, the tests give $s=1$ and $r\equiv\pm11\pmod{480}$. More precisely,
\[
    (j,r)\equiv(8,11)\quad\text{or}\quad(8,-11)\pmod{6240}.
\]

To describe the full list of congruences, denote by $\sol$ the set of triples $(j,r,s)$ occurring in \cref{tab:solutions}. Define
\[
    \rep_0=\sol\cup\{(-3,1,1),\,(-1,1,1),\,(-1,3,1),\,(0,3,-1),\,(0,3,1)\}.
\]
To form $\rep$ from $\rep_0$, allow either sign of the second index. For each resulting triple $(J,R,s)$ with $J$ even, also allow the change
\begin{equation}\label{eq:reflection}
    (J,R,s)\longmapsto(-J,R,-s).
\end{equation}
There are six triples in $\rep_0$ with $J$ positive and even, and both values of $s$ already occur in $\rep_0$ for $J=0$. Thus $\rep$ has $2(22+6)=56$ elements. The reason for including negative indices is that, for odd $r$, replacing $r$ by $-r$ leaves $V(j,r,s)$ unchanged. For even $j$, $L_{-j}=L_j$ and $F_{-j}=-F_j$, so the operation in \eqref{eq:reflection} also preserves $V(j,r,s)$.

\begin{proposition}\label{prop:base}
    If $(j,r,s)$ satisfies the hypotheses of \cref{thm:squares} and $V(j,r,s)$ is a square, there is a unique $(J,R,s)\in\rep$ such that
    \[
        j\equiv J\pmod{6240},\qquad r\equiv R\pmod{6240}.
    \]
\end{proposition}

\begin{proof}
    Fix a row of \cref{tab:moduli} with first entry $\mu$. For each modulus $N$ in that row, the recurrence gives $(F_{480\mu},F_{480\mu+1})\equiv(0,1)\pmod N$. Thus $480\mu$ is a common period of both sequences modulo $N$, since the recurrence is invertible and $L_n=2F_{n+1}-F_n$.

    Start with all $0\le j,r<480$ with $r$ odd and $s=\pm1$. For each surviving triple $(j,r,s)$, take all $\mu^2$ lifts of $(j,r)$ modulo $480\mu$, keeping $s$ fixed. Retain a lift if $V$ is a square modulo every $N$ in the row. After each of the first five rows, reduce both indices modulo $480$ and discard repeated triples. Every solution survives.

    After the fifth row, taking both indices in $[-240,240)$ gives $\rep$. Of the $56\cdot13^2=9464$ lifts in the last row, 56 remain. Taking their indices in $[-3120,3120)$ gives $\rep$ again. For each fixed $s$, the pairs $(J,R)$ with $(J,R,s)\in\rep$ are distinct modulo $480$, so the representative is unique.
\end{proof}

\begin{table}[htbp]
    \centering
    \small
    \begin{tabular}{r@{\quad}lrrr}
        \toprule
        $\mu$ & Moduli $N$                            & Tested & Retained & Projected \\
        \midrule
        1     & $7,9,11,23,41,47,61,64,241,1601,3041$ & 230400 & 236      & 236       \\
        3     & $17,19,181,541$                       & 2124   & 270      & 134       \\
        14    & $13,29,71,83,211,449,769,911$         & 26264  & 308      & 80        \\
        4     & $641,769,1103,2207,3167$              & 1280   & 276      & 60        \\
        15    & $101,151,181,401,1801$                & 13500  & 470      & 56        \\
        \midrule
        13    & $79,103,131,233,521,859,1249,1951,$   & 9464   & 56       & 56        \\
              & $2081,2731,3121$                      &        &          &           \\
        \bottomrule
    \end{tabular}
    \par\medskip
    \caption{The sieve in \cref{prop:base}. The last three columns count the triples $(j,r,s)$ tested, those retained and their distinct reductions modulo $480$.}\label{tab:moduli}
\end{table}

\subsection{Comparing a solution with its representative}

Fix a triple $(j,r,s)$ as in \cref{thm:squares} for which $V(j,r,s)$ is a square, and write $z^2=V(j,r,s)$ with $z\in\Z$. Take the representative $(J,R,s)\in\rep$ given by \cref{prop:base}. Each triple in $\rep$ gives a square by substitution. It remains to prove that $(j,r)=(J,R)$.

No finite set of fixed moduli can force this equality. For example, $V(8,11,1)=65^2$. Take a common period of both sequences for all the chosen moduli. Adding $6240$ times this period to either index gives a different pair $(j,r)\equiv(8,11)\pmod{6240}$ for which $V(j,r,1)$ is still congruent to $65^2$ modulo every chosen modulus.

Cohn~\cite[\S\S2--3]{CohnLucas1965} compares a single index with one known to give a square and chooses a Lucas number as modulus according to their difference. Ga\'al, Peth\H{o} and Pohst~\cite[\S\S4--5]{GaalPethoPohst1994} combine this idea with a preliminary congruence sieve for index form equations in dihedral quartic fields. When $(j,r)\ne(J,R)$, we choose the modulus according to the largest power of two dividing both $j-J$ and $r-R$.

To arrange that $(J,R,s)\in\rep_0$, first reverse the signs of $r$ and $R$ if $R<0$. If $J$ is negative and even, then $j$ is even as well, so we apply \eqref{eq:reflection} to both triples. We keep the same notation for the resulting triples, including their common sign $s$. Both values of $V$ are unchanged, although $j$ or $r$ may now be negative.

Suppose that $(j,r)\ne(J,R)$. Set $k=\min\{v_2(j-J),v_2(r-R)\}$, so that $2^k$ is the largest power of two dividing both differences. Write
\begin{equation}\label{eq:offsets}
    j=J+2^k a_*,\qquad r=R+2^k b_*,
\end{equation}
where $a_*,b_*$ are integers. By the choice of $k$, at least one is odd, even if one difference vanishes. Since $6240=2^5\cdot195$, we have $k\ge5$, and $195$ divides both $a_*$ and $b_*$. We shall use the parity of the quotients to change signs and their common odd divisors to vary the modulus.

To see how a shift by $2^k$ can change the signs of the sequence terms, set $n_*=2^{k-1}$ and consider the modulus $L_{n_*}$. Take $(J,R,s)=(4,1,-1)$ and suppose that $a_*$ is odd and $b_*$ is even. For every positive even $n$, \eqref{eq:binet} gives $\phi^{2n}\equiv-1\pmod{L_n\OK}$. Since $\phi$ is a unit, we may raise this congruence to any integral power $t$. As $5\nmid L_n$ by \eqref{eq:pell}, another application of \eqref{eq:binet} gives
\begin{equation}\label{eq:lucas-shift}
    (F_{I+2nt},L_{I+2nt})\equiv(-1)^t(F_I,L_I)\pmod{L_n}\qquad(I,t\in\Z).
\end{equation}
Taking $n=n_*$, we obtain
\[
    z^2\equiv -L_4 F_1+2F_4=-1\pmod{L_{n_*}}.
\]
However, $L_{n_*}\equiv3\pmod4$, by repeated doubling from $L_4=7$. This is a contradiction.

For the same triple, if $a_*$ is even and $b_*$ is odd, we obtain $z^2\equiv-13\pmod{L_{n_*}}$. For instance, $L_{16}\equiv10\pmod{13}$ and $L_{32}\equiv7\pmod{13}$. For $a\in\Z$ and positive odd $b$, we write $\jac{a}{b}$ for the Jacobi symbol, with $\jac{a}{1}=1$. Since both Lucas numbers are congruent to $3$ modulo $4$, quadratic reciprocity gives $\jac{-13}{L_{16}}=-1$ and $\jac{-13}{L_{32}}=1$. Since every positive divisor $d$ of $195$ divides both $a_*$ and $b_*$, we may replace $n_*$ by $dn_*$. We use the odd part of $L_{dn_*}$ as modulus, since $L_{dn_*}$ is even when $3\mid d$. In some cases the parities of $a_*$ and $b_*$ alone do not suffice to exclude a solution. We shall also use their residues modulo $4$ and $8$.

\section{Hilbert reciprocity and quadratic characters of Lucas sequences}\label{sec:characters}

\subsection{The choice of modulus}

Let $K$ be a real quadratic field of discriminant $m$. In this section $u$ may be any unit of $\OK$ with $u>1$ and norm $-1$. Write $u=(A+B\sqrt m)/2$ with $A,B\in\Z_{>0}$. Define $G_n,C_n,f_n$ and $V_K(j,r,s)$ as in \cref{sec:reduction} for this choice of $u$. Fix $s=\pm1$. For distinct pairs $(j,r),(J,R)\in\Z^2$, write the differences as in \eqref{eq:offsets}, taking $2^k$ to be the largest power of two dividing both. Assume that $k\ge2$ and set $n_*=2^{k-1}$. Choose a positive odd common divisor $d$ of $a_*,b_*$ and take $n=dn_*$. Then
\[
    j=J+2n(a_*/d),\qquad r=R+2n(b_*/d).
\]
Fix an integer $h\ge1$. To retain the last $h$ binary digits of each quotient, set $q=2^h$ and $\kappa=2^{h-1}$. Write $M_q(n)$ for the odd part of $G_{\kappa n}$. Take $a,b$ to be the least nonnegative residues of $a_*/d,b_*/d$ modulo $q$.

\begin{lemma}\label{lem:residue}
    For $k\ge2$, we have
    \[
        V_K(j,r,s)\equiv V_K(J+2na,R+2nb,s)\pmod{M_q(n)} .
    \]
\end{lemma}

\begin{proof}
    For $M_q(n)=1$ the congruence holds for all integers. Otherwise, since $\kappa n$ is even, $u^{2\kappa n}\equiv-1\pmod{M_q(n)\OK}$. Thus the image of $u^{2n}$ in $(\OK/M_q(n)\OK)^\times$ has order dividing $q$. The substitutions $j\mapsto J+2na$ and $r\mapsto R+2nb$ preserve the parities of the indices. Also $M_q(n)$ is prime to $m$ by \eqref{eq:pell}. We may therefore use \eqref{eq:binet} to obtain the congruence.
\end{proof}

By \cref{lem:residue}, a Jacobi symbol of $-1$ for $V_K(J+2na,R+2nb,s)$ modulo $M_q(n)$ rules out the triple $(j,r,s)$. Although $a,b$ take only finitely many values, the integer $n$ is unbounded. The proof of the lemma suggests how to remove $n$ from the numerator. At every prime of $K$ above a prime divisor of $M_q(n)$, the image of $u^{2n}$ in the residue field has order exactly $q$, since its $\kappa$-th power is $-1$. We therefore replace $u^{2n}$ by a primitive $q$-th root of unity, keeping track of the prime at which the two agree. We carry this out for polynomials in the sequence terms and allow $q$ to be a power of an odd prime as well.

\subsection{Cyclotomic specialisation and the norm formula}\label{sec:fixed-numerator}

Fix a prime $\ell$ and set $q=\ell^h$ with $h\ge1$. Choose a primitive $q$-th root of unity $\zeta$. For each positive multiple $n$ of $\ell$, define
\begin{equation}\label{eq:cyclotomic}
    \mathcal M_q(n)=u^{-n\varphi(q)}\Phi_q(u^{2n}),
\end{equation}
where $\Phi_q$ is the $q$-th cyclotomic polynomial and $\varphi$ is Euler's totient function. For $\ell=2$, we have $\mathcal M_q(n)=G_{2^{h-1}n}$. For odd $\ell$, expansion about the middle term gives
\[
    \mathcal M_q(n)=1+\sum_{a=1}^{(\ell-1)/2}G_{2a\ell^{h-1}n}.
\]
In particular, $\mathcal M_3(n)=1+G_{2n}$.

In either case $\mathcal M_q(n)$ is a positive integer. We write $M_q(n)$ for its largest divisor relatively prime to $2q$. For $\ell=2$ this is the odd part of $G_{\kappa n}$ used in \cref{lem:residue}.

Fix a finite list of pairs $(I,a)\in\Z^2$. Each pair specifies an index $I+2na$, with $I$ and $a$ fixed as $n$ varies. Take a nonzero polynomial $\mathcal P$ with integer coefficients and one pair of variables for each entry of the list. Denote by $V_n$ its value on the pairs $(G_{I+2na},C_{I+2na})$.

In \eqref{eq:binet} we have $u^{I+2na}=u^I(u^{2n})^a$ and $(-1)^{I+2na}=(-1)^I$. Thus $V_n$ depends on $n$ only through powers of $u^{2n}$. Replacing each $(u^{2n})^a$ by $\zeta^a$ and its inverse by $\zeta^{-a}$ gives a fixed number $W$.

In the application to the square equation, we take the two pairs $(J,a)$ and $(R,b)$ from \cref{lem:residue} and the polynomial
\[
    \mathcal P(X_1,Y_1,X_2,Y_2)=X_1Y_2+2sY_1.
\]
Thus $V_n=V_K(J+2na,R+2nb,s)$. Under the substitution, the powers $u^{J+2na}$ and $u^{R+2nb}$ become $\xi=u^J\zeta^a$ and $\psi=u^R\zeta^b$, respectively. Since $R$ is odd in the square equation, we obtain
\begin{equation}\label{eq:W}
    W=\frac{(\xi+(-1)^J\xi^{-1})(\psi+\psi^{-1})+2s(\xi-(-1)^J\xi^{-1})}{\sqrt m}.
\end{equation}

To determine a field containing $W$, write
\[
    \eta_a=\zeta^a+\zeta^{-a},\qquad
    w_a=\sqrt m\,(\zeta^a-\zeta^{-a})
\]
for $a\in\Z$. Substituting in \eqref{eq:binet} and using $2u^I=G_I+C_I\sqrt m$, we see that the pair attached to $(I,a)$ becomes
\[
    \left(\frac{G_I\eta_a+C_Iw_a}{2},\frac{C_I\eta_a+G_Iw_a/m}{2}\right).
\]
The recurrence $w_{a+1}=\eta_1w_a-w_{a-1}$ also holds with $w$ replaced by $\eta$. Since $\eta_0=2$ and $w_0=0$, all the terms lie in $H=\Q(\eta_1,w_1)$. Thus $W\in H$.

We apply reciprocity in $H$. Write $\OH$ for its ring of integers. For $q=2$, we have $H=\Q$. For $q>2$, the field $\Q(\eta_1)$ is the maximal real subfield of $\Q(\zeta)$ and $w_1^2=m(\eta_1^2-4)<0$. Thus $[H:\Q]=\varphi(q)$. The embeddings of $H$ are given by
\[
    (\eta_1,w_1)\longmapsto(\eta_\gamma,w_\gamma),\qquad \gamma\in(\Z/q\Z)^\times .
\]
For $q>2$, each embedding $\eta_1\mapsto\eta_\gamma$ has two extensions to $H$, since the image of $w_1$ must be one of the roots $\pm w_\gamma$ of $\mathsf X^2-m(\eta_\gamma^2-4)$. These extensions correspond to $\gamma$ and $-\gamma$. This argument also applies when $K\subseteq\Q(\zeta)$. By the recurrences above, the embedding indexed by $\gamma$ sends $(\eta_a,w_a)$ to $(\eta_{\gamma a},w_{\gamma a})$ for every $a\in\Z$.

In the original expressions in powers of $u$ and $\zeta$, multiplication by $m$ clears the denominator of each specialised sequence term. Hence $m^{\deg\mathcal P}W\in\OH$, and in \eqref{eq:W} already $mW\in\OH$.

To compare $W$ with $V_n$ at the prime divisors of $M_q(n)$, we seek an algebraic integer in $H$ whose prime divisors away from $2q$ impose the congruence $u^{2n}\equiv\zeta$ in $K(\zeta)$. For a similar use of a linear factor and local squares in the field of specialisation, see Frei, Loughran and Sofos~\cite[\S\S4.5--4.6]{FreiLoughranSofos2018}. Define
\begin{equation}\label{eq:omega}
    \begin{aligned}
        \Omega_n & =(1-(-1)^n\zeta^{-1})(u^n-\zeta u^{-n})  \\
                 & =G_n(1-(-1)^n\eta_1/2)+(-1)^n C_n w_1/2.
    \end{aligned}
\end{equation}
The factor $u^n-\zeta u^{-n}$ gives the required congruence. Multiplication by $1-(-1)^n\zeta^{-1}$ makes the product lie in $H$. In the norm calculation, the product of the first factors over the primitive powers of $\zeta$ has no prime factors outside $2q$.

\begin{lemma}\label{lem:norm}
    We have $\Omega_n\in\OH$ and
    \begin{equation}\label{eq:norm}
        \Nm_{H/\Q}\Omega_n=\Phi_q((-1)^n)\mathcal M_q(n).
    \end{equation}
    If a prime $\pp$ of $H$ divides $\Omega_n$ and lies above a rational prime $p_0\nmid 2qm$, then $W\equiv V_n\pmod{\pp}$.
\end{lemma}

\begin{proof}
    The first expression in \eqref{eq:omega} shows that $\Omega_n$ is integral, and the second shows that it belongs to $H$. In the second expression, the embedding indexed by $\gamma$ replaces $\eta_1,w_1$ by $\eta_\gamma,w_\gamma$. Reversing the expansion, we obtain the product of the first expressions with $\zeta$ replaced by its primitive powers. The first factors multiply to $\Phi_q((-1)^n)$ and the second factors to $\mathcal M_q(n)$ by \eqref{eq:cyclotomic}. This also gives $2G_n$ when $q=2$, since $n$ is then even.

    Choose a prime of $K(\zeta)$ above $\pp$. At this prime the first factor in \eqref{eq:omega} is a unit, since its product over the primitive powers of $\zeta$ has no prime divisor outside $2q$. Thus $\zeta\equiv u^{2n}$ there, and $\sqrt m$ is a unit since $p_0\nmid m$. Substitution therefore gives $W\equiv V_n$ there. As $W,V_n\in H$ and $W$ is integral at $\pp$, the congruence holds in the localisation $(\OH)_{\pp}$.
\end{proof}

\subsection{Periodicity of the Jacobi symbols}

Suppose that $W\ne0$. Write $Q$ for the product of the rational primes $p_0\nmid2qmB$ for which $W$ vanishes modulo some prime of $H$ above $p_0$. We take $Q=1$ if there are no such primes. Since $m^{\deg\mathcal P}W$ is integral, these are precisely the primes outside $2qmB$ dividing $\abs{\Nm_{H/\Q}(m^{\deg\mathcal P}W)}$. In \eqref{eq:W} the polynomial has degree two, but $mW$ is already integral. Replacing $m^2W$ by $mW$ changes the norm only by a factor supported on primes dividing $m$, so $\Nm_{H/\Q}(mW)$ gives the same $Q$.

Suppose that $p_0$ is an odd prime dividing $mB$. At every prime of $K$ above $p_0$, the identities $(2u-A)^2=mB^2$ and $A^2+4=mB^2$ give $u^2\equiv-1$ in the residue field. If $p_0\ne\ell$, then $p_0\nmid\mathcal M_q(n)$, since $\Phi_q((-1)^n)$ is either $1$ or $\ell$ for $\ell\mid n$. If $p_0=\ell$, the definition of $M_q(n)$ removes all factors of $p_0$. Thus $M_q(n)$ is relatively prime to $mB$.

By \cref{lem:norm}, $M_q(n)$ is the part of $\Nm_{H/\Q}\Omega_n$ prime to $2q$, hence its odd part when $q=2^h$. At every prime ideal $\pp\mid\Omega_n$ away from $2q$ we have $V_n\equiv W\pmod{\pp}$. Since $W$ is independent of $n$, we can use Hilbert reciprocity to express each nonzero Jacobi symbol as a product of Hilbert symbols over a fixed finite set of places.

\begin{theorem}\label{thm:period}
    Fix $q=\ell^h$, the list of pairs $(I,a)$ and the polynomial $\mathcal P$ as in \cref{sec:fixed-numerator}. Suppose that $W\ne0$, and let $Q$ be as above. Then
    \[
        n\longmapsto\jac{V_n}{M_q(n)}
    \]
    is periodic on the positive multiples of $\ell$. More precisely, suppose that $n$ and $\widetilde n$ are positive multiples of $\ell$ with $\widetilde n\equiv n\pmod4$. Their symbols agree if
    \begin{equation}\label{eq:period}
        u^{\widetilde n}\equiv u^n
        \begin{cases}
            \pmod{2Q\OK}      & \text{if }\ell=2,             \\
            \pmod{2\ell Q\OK} & \text{if }\ell\text{ is odd}.
        \end{cases}
    \end{equation}
\end{theorem}

\begin{proof}
    Suppose that a prime $p_0$ divides both $V_n$ and $M_q(n)$. Then $p_0\nmid2qmB$, and \cref{lem:norm} gives a prime $\pp\mid\Omega_n$ above $p_0$ at which $W\equiv V_n\equiv0$. Hence $p_0\mid Q$. For each $p_0\mid Q$, \eqref{eq:period} preserves $V_n$ and $\mathcal M_q(n)$ modulo $p_0$, since $u$ and $\sqrt m$ are units at the primes above $p_0$. As $p_0\nmid2q$, the two Jacobi symbols vanish together. Suppose henceforth that they are nonzero.

    For each place $v$ of $H$, write $(\cdot,\cdot)_v$ for the quadratic Hilbert symbol on the completion $H_v$. Let $\Sigma$ consist of the infinite places, the primes above $2qmB$ and the primes at which $W$ is not a unit. Outside $\Sigma$, only primes dividing $\Omega_n$ can contribute to the product of $(W,\Omega_n)_v$. Conversely, if $\pp\mid\Omega_n$ lies above $p_0\nmid2q$, then $p_0\mid M_q(n)$, so $p_0\nmid mB$ and $p_0\nmid V_n$. Thus $W\equiv V_n\not\equiv0\pmod{\pp}$ by \cref{lem:norm}, giving $\pp\notin\Sigma$.

    For a finite prime $\pp$ of $H$ and $x\in H^\times$, write $\ord_{\pp}(x)$ for the exponent of $\pp$ in $x\OH$ and $f_{\pp}$ for the residue degree. At each $\pp\mid\Omega_n$ above $p_0\nmid2q$, the quadratic character of the residue field restricts to the $f_{\pp}$-th power of the Legendre symbol on $\mathbb F_{p_0}^\times$. Thus the formula for the Hilbert symbol at an odd prime~\cite[(12.4.10)]{Voight2021} gives
    \[
        (W,\Omega_n)_{\pp}=\jac{V_n}{p_0}^{f_{\pp}\ord_{\pp}(\Omega_n)}.
    \]
    For $p_0\mid M_q(n)$, \eqref{eq:norm} gives $\sum_{\pp\mid p_0} f_{\pp}\ord_{\pp}(\Omega_n)=\ord_{p_0}(M_q(n))$, where $\ord_{p_0}$ is the usual $p_0$-adic valuation. Multiplying over all primes outside $\Sigma$, we obtain
    \begin{equation}\label{eq:outside}
        \prod_{\pp\notin\Sigma}(W,\Omega_n)_{\pp}=\jac{V_n}{M_q(n)}.
    \end{equation}

    By \eqref{eq:outside} and Hilbert reciprocity~\cite[Corollary~14.6.2]{Voight2021}, it suffices to show that $\Omega_{\widetilde n}/\Omega_n$ is a square at each place of $\Sigma$. At infinity this follows from positivity for $q=2$ and the absence of real places otherwise. At a finite $\pp\in\Sigma$ above $p_0\nmid2q$, both $\Omega_n$ and $\Omega_{\widetilde n}$ are units. Reduce at a prime of $K(\zeta)$ above $\pp$. We have $u^{\widetilde n}\equiv u^n$ by \eqref{eq:period} if $p_0\mid Q$, and by $u^4\equiv1$ and $\widetilde n\equiv n\pmod4$ otherwise, since then $p_0\mid mB$. Thus \eqref{eq:omega} gives $\Omega_{\widetilde n}\equiv\Omega_n\pmod{\pp}$ in $H$, and Hensel's lemma applies.

    Now take $\pp$ above $p_0\mid2q$. Choose a valuation $v_{\pp}$ on $K(\zeta)$ above $\pp$ with $v_{\pp}(p_0)=1$ and $v_{\pp}(0)=+\infty$. On $H^\times$ we have $v_{\pp}=\ord_{\pp}/\ord_{\pp}(p_0)$. Set $\varepsilon=u^{(\widetilde n-n)/4}$. Since $n$ and $\widetilde n$ have the same parity, \eqref{eq:omega} gives
    \begin{equation}\label{eq:local-quotient}
        \frac{\Omega_{\widetilde n}}{\Omega_n}-1
        =(\varepsilon^4-1)+\frac{\zeta(\varepsilon^4-\varepsilon^{-4})}{u^{2n}-\zeta}.
    \end{equation}

    We first bound $v_{\pp}(u^{2n}-\zeta)$. For $p_0=2$ and $q$ odd, the valuation is zero. Indeed, the reduction of $u$ has order dividing three, $\zeta$ retains order $q$, and $3\mid n$ if $\ell=3$. For $p_0=\ell$, the valuation is zero unless $u^{2n}$ reduces to one. In that case write $u^{2n}$ as the $\ell$-th power of $u^{2n/\ell}$ for odd $\ell$, or the fourth power of $u^{n/2}$ for $\ell=2$. In either case the indicated root reduces to one in characteristic $\ell$. Since it lies in $K$, its difference from one has valuation at least $1/2$. The binomial theorem gives $v_{\pp}(u^{2n}-1)>1$, so
    \[
        v_{\pp}(u^{2n}-\zeta)=v_{\pp}(1-\zeta)=1/\varphi(q).
    \]
    The last equality follows from $\Phi_q(1)=\ell$, since all primitive powers of $\zeta$ give the same valuation.

    For odd $p_0=\ell$, we have $v_{\pp}(\varepsilon^4-1)\ge1$ by \eqref{eq:period} and $v_{\pp}(u^{2n}-\zeta)<1$, so \eqref{eq:local-quotient} has positive valuation. For $p_0=2$, \eqref{eq:period} implies that $\varepsilon^4$ and hence $\varepsilon$ reduce to one. Thus $v_{\pp}(\varepsilon-1)\ge1/2$ and $c=(\varepsilon^2-1)/2$ is integral at this place. If two is unramified in $K$, then $v_{\pp}(\varepsilon-1)\ge1$ and $c$ reduces to zero. Otherwise the residue field of $K$ is $\mathbb F_2$. In either case
    \[
        v_{\pp}(\varepsilon^4-1)=v_{\pp}(4c(c+1))>2.
    \]
    Since $v_{\pp}(\varepsilon^4+1)=1$ and $v_{\pp}(u^{2n}-\zeta)\le1$, both terms on the right of \eqref{eq:local-quotient} have valuation greater than two. Thus for every $\pp\mid2q$ we have $v_{\pp}(\Omega_{\widetilde n}/\Omega_n-1)>2v_{\pp}(2)$, so Hensel's lemma applied at $1$ gives a square root of $\Omega_{\widetilde n}/\Omega_n$ in $H_{\pp}$.

    This proves equality of the symbols. If $T$ is the order of $u$ modulo the ideal in \eqref{eq:period}, then $\operatorname{lcm}(4,\ell,T)$ is a period on the positive multiples of $\ell$.
\end{proof}

\subsection{A finite set of tests}\label{sec:tests}

We return to \cref{lem:residue} and take $q=2^h$. Fix $J,R\in\Z$ and $s=\pm1$. We assume that $R$ is odd so that \eqref{eq:W} applies. Consider a family of comparisons \eqref{eq:offsets} with $k\ge5$ and fixed residues of $a_*,b_*$ modulo $q$. Fix a finite set $\mathcal D$ of positive odd integers such that every $d\in\mathcal D$ divides both $a_*$ and $b_*$ for every comparison in the family.

Write $W$ for the value in \eqref{eq:W} with $d=1$, so that $a,b$ are the least nonnegative residues of $a_*,b_*$ modulo $q$. Suppose $W\ne0$. For $d\in\mathcal D$, take $\gamma\equiv d^{-1}\pmod q$. Dividing $a_*,b_*$ by $d$ replaces their residues by $\gamma a,\gamma b$ modulo $q$. By \cref{sec:fixed-numerator}, the resulting value in \eqref{eq:W} is the image of $W$ under the embedding of $H$ indexed by $\gamma$. Its norm is unchanged, so the same $Q$ works for every $d\in\mathcal D$.

For the finite calculations, we use a convenient multiple of the modulus in \eqref{eq:period}. As in \cite[\S6]{GaalPethoPohst1994}, we keep the initial terms as well as the cycle of a sequence of residues. Choose a positive multiple $T_{\rm per}$ of 8 for which
\begin{equation}\label{eq:return}
    (f_{T_{\rm per}},f_{T_{\rm per}+1})\equiv(0,1)\pmod{32Q}.
\end{equation}
Such a return exists since the recurrence is invertible modulo $32Q$. In \cref{sec:solutions,sec:four} we take the least such multiple. We have $u^{T_{\rm per}}\equiv1\pmod{32Q\OK}$ since $u^{T_{\rm per}}=f_{T_{\rm per}-1}+f_{T_{\rm per}}u$. Starting with $16\bmod T_{\rm per}$, double modulo $T_{\rm per}$ until the first repetition. Each residue determines the next, so the list contains precisely the residues of $n_*=2^{k-1}$ for $k\ge5$.

For each residue $\rho$ in the list and each $d\in\mathcal D$, take $n_0$ to be the representative of $d\rho$ modulo $T_{\rm per}$ in $\{1,\ldots,T_{\rm per}\}$. For this $d$, write $a,b$ for the least nonnegative residues of $d^{-1}a_*,d^{-1}b_*$ modulo $q$, respectively.

\begin{corollary}\label{cor:finite}
    Suppose $W\ne0$. If for each $\rho$ in the list there is a $d\in\mathcal D$ such that
    \begin{equation}\label{eq:test}
        \jac{V_K(J+2n_0 a,R+2n_0 b,s)}{M_q(n_0)}=-1,
    \end{equation}
    then $V_K(j,r,s)$ is not a square for any comparison in this family.
\end{corollary}

\begin{proof}
    For a comparison in the family, take $\rho\equiv n_*\pmod{T_{\rm per}}$ and choose $d$ as in \eqref{eq:test}. Then $n=dn_*\equiv n_0\pmod{T_{\rm per}}$. Both indices are multiples of eight and $u^n\equiv u^{n_0}\pmod{2Q\OK}$ by \eqref{eq:return}. With $a,b$ fixed, \cref{thm:period} gives the same symbol $-1$ at $n$. By \cref{lem:residue}, the new numerator is congruent to $V_K(j,r,s)$ modulo $M_q(n)$, so $V_K(j,r,s)$ cannot be a square.
\end{proof}

\section{Solutions of the Fibonacci--Lucas equation}\label{sec:solutions}

We return to $K=\Q(\sqrt5)$ and take $u=\phi$, so $A=B=1$. For the $21$ triples in $\rep_0$ other than $(-1,1,1)$ we apply \cref{cor:finite} with $q=2,4,8$. The corresponding fields $H$ have degrees $1,2,4$, respectively. We treat $(-1,1,1)$ separately.

\subsection{The cases covered by quadratic characters}

Since $6240=32\cdot195$, every positive divisor of $195$ divides both offsets $a_*,b_*$ in \eqref{eq:offsets}. We use these eight divisors as multipliers. For a related choice between $d=1$ and $d=5$, see McDaniel~\cite[proof of the Main Theorem, Cases~1 and~2]{McDaniel1998}.

For example, take $(J,R,s)=(3,1,-1)$, so $V(3,1,-1)=0$. Suppose $a_*\equiv b_*\equiv1\pmod8$. At $h=3$, taking $a=b=1$ in \eqref{eq:W} and multiplying over the four odd powers of $\zeta$ gives $\Nm_{H/\Q}(5W)=108100=2^2\cdot5^2\cdot23\cdot47$. Thus $Q=1081$ and the first return in \eqref{eq:return} gives $T_{\rm per}=96$. In \cref{cor:finite} we can take
\[
    \begin{array}{c|rrr}
        \rho & 16 & 32 & 64 \\ \hline
        d    & 1  & 1  & 5  \\
        n_0  & 16 & 32 & 32 \\
        a=b  & 1  & 1  & 5
    \end{array}
\]
In each column the Jacobi symbol in \eqref{eq:test} is $-1$. In the third column, taking $d=1$ would give the symbol $1$. For $d=5$ we have $5\cdot64\equiv32\pmod{96}$ and $5^{-1}\equiv5\pmod8$. Since $L_{128}$ is odd, the third column gives
\[
    \jac{V(323,321,-1)}{L_{128}}=-1.
\]
The next residue after 64 is 32. The residue 16 occurs only once, and omitting it would leave the case $k=5$ undecided.

\begin{proposition}\label{prop:coverage}
    Suppose that $(J,R,s)\in\rep_0$ and $(J,R,s)\ne(-1,1,1)$. If $V(j,r,s)$ is a square and $(j,r)\equiv(J,R)\pmod{6240}$, then $(j,r)=(J,R)$.
\end{proposition}

\begin{proof}
    Suppose that $(j,r)\ne(J,R)$ and write the indices as in \eqref{eq:offsets}. For each of the 21 triples, there are $8^2-4^2=48$ residue pairs $(a_*,b_*)$ modulo eight with at least one odd entry. For each pair, we apply the tests of \cref{sec:tests} in order for $q=2,4,8$.

    For $d=1$, reduce $a_*,b_*$ modulo $q$ in \eqref{eq:W} and compute $\Nm_{H/\Q}(5W)$ by multiplying over the distinct odd powers of $\zeta$, using $\zeta^{q/2}=-1$ and $\phi^2=\phi+1$. If the norm vanishes, pass to the next level. Otherwise, take $Q$ to be the product of its distinct prime divisors other than $2$ and $5$. Use the first return in \eqref{eq:return}, retaining the residues before the cycle as well as those in it.

    A level succeeds if for every residue $\rho$ in the list some positive divisor $d$ of $195$ gives \eqref{eq:test}. The numbers of cases with first successful level $h=1,2,3$ are $704,280,24$, respectively. Since their sum is $21\cdot48$, \cref{cor:finite} excludes every case.
\end{proof}

\subsection{The remaining pair of indices}

For $(J,R,s)=(-1,1,1)$ with $a_*$ even and $b_*$ odd, \eqref{eq:lucas-shift} gives $V(j,r,1)\equiv3\pmod{L_{n_*}}$. Doubling from $L_8=47$ by $L_{2n}=L_n^2-2$ for even $n$ gives $L_{n_*}\equiv-1\pmod{12}$, so $\jac{3}{L_{n_*}}=1$. Since this symbol does not rule out a square, we use the indices $(j+r)/2$ and $(j-r)/2$ to factor $V(j,r,1)$ and apply \eqref{eq:lucas-shift} to the two factors separately.

\begin{proposition}\label{prop:exception}
    Suppose $j>0$, $j\equiv-1\pmod{6240}$ and $r\equiv1\pmod{6240}$. Then $L_jF_r+2F_j$ is not a square.
\end{proposition}

\begin{proof}
    Suppose that $L_jF_r+2F_j$ is a square. Set $t_\pm=(j\pm r)/2$ and write $X=L_{t_+}+L_{t_-}$ and $Y=F_{t_+}+F_{t_-}$. Since $r$ is odd, \eqref{eq:binet} gives
    \[
        (X+Y\sqrt5)^2=4(\phi^{t_+}+\phi^{t_-})^2=4\phi^j(\sqrt5 F_r+2).
    \]
    Comparing coefficients of $\sqrt5$ gives $XY=L_jF_r+2F_j$. Since $(t_+,t_-)\equiv(0,-1)\pmod6$ and both sequences have period six modulo four, $X\equiv Y\equiv1\pmod4$. By \eqref{eq:pell},
    \[
        (L_{t_+}-L_{t_-})X-5(F_{t_+}-F_{t_-})Y=8.
    \]
    Thus $X$ and $Y$ are coprime. Since $XY$ is a square, $\abs X$ and $\abs Y$ are squares. Neither $X$ nor $Y$ can be a negative square, since both are $1\bmod4$.

    Write $2n$ for the largest power of two dividing both $t_+$ and $t_-+1$. Both are multiples of $3120$ and they cannot both vanish since $j>0$. Thus $n\ge8$. We have $t_+=2na_+$ and $t_-=-1+2na_-$, where $a_+,a_-\in\Z$ are not both even. By \eqref{eq:lucas-shift},
    \[
        X\equiv 2(-1)^{a_+}-(-1)^{a_-},\qquad Y\equiv(-1)^{a_-}\pmod{L_n}.
    \]
    If $a_-$ is odd, then $Y\equiv-1$. Otherwise $a_+$ is odd and $X\equiv-3$. But $L_n\equiv-1\pmod{12}$ by doubling from $L_8$, so $\jac{-1}{L_n}=\jac{-3}{L_n}=-1$, a contradiction.
\end{proof}

\begin{proof}[Proof of \cref{thm:squares}]
    Given a solution, choose its representative by \cref{prop:base} and make the simultaneous changes of sign described in \cref{sec:residues}. If the resulting representative is $(-1,1,1)$, its first index is odd, so \eqref{eq:reflection} was never applied. Thus $j>0$ and \cref{prop:exception} applies. In every other case, \cref{prop:coverage} gives equality with the representative. Undoing the changes of sign gives equality with an element of $\rep$ having both indices positive. These elements are precisely the triples of $\sol$. Conversely, the values of $\abs z$ in \cref{tab:solutions} are verified by substitution.
\end{proof}

\section{Four other quadratic subfields}\label{sec:four}

\begin{proof}[Proof of \cref{thm:primes}]
    By Gras~\cite[\S3]{GrasQuartic1981}, it suffices to consider totally real fields. For each $p\in\{13,53,101,2213\}$, take $K=\Q(\sqrt p)$. Since $p\equiv5\pmod8$, we have $m=p$. In the order given, the positive integral solutions of $A^2+4=pB^2$ with $B$ least are
    \[
        (A,B)=(3,1),\ (7,1),\ (20,2),\ (47,1).
    \]
    In the third case $B=1$ is impossible since $101-4=97$ is not a square. Thus $(A+B\sqrt p)/2$ is the fundamental unit in each case.

    To find the triples satisfying \eqref{eq:necessary} and condition~\textup{(i)} of \cref{thm:correspondence}, we repeat the sieve of \cref{prop:base} for $V_K(j,r,s)$ with $\mu=1,21$. We use all $2\le N\le2500$ for which $(f_{480\mu},f_{480\mu+1})\equiv(0,1)\pmod N$. Condition~\textup{(i)} requires $G_j\bmod4\in\{0,3\}$ and, since the odd part of $G_j$ is squarefree, $9\nmid G_j$. The return congruence holds for $N=36$ at both steps. Since $G_j=2f_{j+1}-Af_j$, each lift determines $G_j$ modulo both $4$ and $9$. We discard any lift failing either test. The first step leaves $10,4,12,4$ triples modulo 480, respectively. Of their lifts modulo $10080$, only $(j,r)\equiv(1,\pm1)\pmod{10080}$ survive, with $s=-1,1,-1,1$, respectively.

    If $r\equiv-1\pmod{10080}$, replace $r$ by $-r$, leaving $s$ unchanged. Since $C_{-r}=C_r$ for odd $r$, this preserves the equation and gives $r\equiv1\pmod{10080}$. Suppose $(j,r)\ne(1,1)$ and use \eqref{eq:offsets} with $J=R=1$. Since $10080=2^5\cdot315$, we have $k\ge5$, and $315$ divides both $a_*$ and $b_*$. We take the positive divisors of $315$ as multipliers in \cref{cor:finite}.

    As in \cref{prop:coverage}, we test the residues of $a_*,b_*$. For opposite parities take $q=2B$, giving $2B^2$ pairs. For two odd entries take $q=4B$, giving $4B^2$ pairs. The four primes give $6,6,24,6$ pairs, respectively, all with $W\ne0$ for $d=1$. Take $Q$ to be the product of the distinct prime divisors of $\abs{\Nm_{H/\Q}(pW)}$ other than $2$ and $p$. For the four primes, the lengths of the lists in \cref{sec:tests} sum to $12,20,920,148$, respectively. For each pair and each $\rho$ on its list, some positive divisor $d$ of $315$ gives \eqref{eq:test}. Hence \cref{cor:finite} excludes all 42 cases.

    Thus the transformed pair is $(1,1)$. Undoing the possible sign change gives $j=1$ and $\abs r=1$, so the original positive indices satisfy $j=r=1$. Now $V_K(1,1,s)=B(A+2s)$ takes the values $1,9,36,49$, respectively, and $G_1=A$ satisfies the conductor condition. By \cref{thm:correspondence} each prime gives one class of generators and one field of conductor $pA$.
\end{proof}

\section{Finiteness for a fixed quadratic subfield}\label{sec:finiteness}

\begin{proof}[Proof of \cref{thm:finite}]
    By Gras~\cite[Proposition~2]{GrasQuartic1981}, it suffices to consider totally real fields. Fix $K=\Q(\sqrt p)$. If such a monogenic field exists, then $K$ satisfies the hypotheses of \cref{thm:correspondence} by \cref{sec:reduction}. We prove that \eqref{eq:necessary} has only finitely many triples $(j,r,s)$ with $j,r>0$, $r$ odd and $s=\pm1$, even without the conductor condition.

    We write $x_1\ll_K x_2$ or $x_1=O_K(x_2)$ if $\abs{x_1}\le c_K\abs{x_2}$ for some $c_K>0$ depending only on $K$. The implied constant in $O(1)$ is independent of $K$.

    Take $L=K(i)$, where $i^2=-1$, and write $h$ for the absolute logarithmic height. For $a\in L\setminus\{0,1\}$, define $R(a)$ as the sum of $\log\Nm\pp$ over the prime ideals of $L$ at which $a$ or $1-a$ is not a unit, divided by $[L:\Q]$. We use the number field $abc$ inequality of Alp\"oge et al. Sutherland~\cite{Sutherland2026ABC} verified Sernau's shorter proof. Fix $1<\kappa<2$ independently of $K$. We apply the inequality over $L$ with exponent $\kappa$ and the primes occurring in $R(a)$. Dividing by $[L:\Q]$ gives $h(a)\le\kappa R(a)+O_K(1)$.

    Set $X=u^j$, $Y=u^r$, $\epsilon=(-1)^j$ and choose $\zeta=1$ for odd $j$ and $\zeta=i$ for even $j$. Define
    \[
        P_+=X(Y+s)+\zeta(Y-s),\qquad P_-=X(Y+s)-\zeta(Y-s).
    \]
    Since $\zeta^2=-\epsilon$, \eqref{eq:binet} and \eqref{eq:necessary} give
    \begin{equation}\label{eq:factorisation}
        P_+P_-=X^2(Y+s)^2+\epsilon(Y-s)^2=\sqrt m\,XYz^2.
    \end{equation}
    If $z=0$, then \eqref{eq:necessary} gives $s=-1$ and $G_jC_r=2C_j$. Thus by \eqref{eq:binet} we have $u^r\le\sqrt m\,C_r=2\sqrt m\,C_j/G_j\le2(u^2+1)/(u^2-1)$, so $r\ll_K1$. Otherwise, take
    \[
        a=-sY\frac{X+\zeta}{X-\zeta},\qquad 1-a=\frac{sP_+}{X-\zeta}.
    \]
    Since $P_+P_-\ne0$ and $(X+\zeta)(X-\zeta)=XG_j$, we have $a\ne0,1$ and $a$ is a unit away from $G_j$. The factors $P_+$ and $P_-$ are coprime away from $2$, since a common odd prime ideal would divide both $Y+s$ and $Y-s$. If a prime away from $2mG_j$ contributes to $R(a)$, its exponent in the numerator ideal of $1-a$ is positive and, by \eqref{eq:factorisation}, even. Each such prime occurs at least twice, so by the product formula these primes contribute at most $\tfrac12 h(1-a)$. The primes above $2mG_j$ contribute at most $\log(2mG_j)$. Hence
    \[
        R(a)\le\log(2mG_j)+\tfrac12 h(1-a)\le\tfrac12 h(a)+O_K(j).
    \]
    The $abc$ inequality gives $(1-\kappa/2)h(a)\ll_K j$, hence $h(a)\ll_K j$ since $\kappa<2$. Now $r\log u/2=h(Y)\le h(a)+2h(X)+O(1)$, so in all cases $r\le 2bj$ for some fixed positive integer $b$.

    Suppose there are infinitely many triples. Then we may take $j\to\infty$ with $s,\epsilon$ fixed and $r$ constant or tending to infinity. Write $\nu\in\{0,1\}$ for the residue of $j+r$ modulo two and set
    \[
        v=u^{-j},\qquad w=u^{-r},\qquad Z=\abs z u^{-\lfloor(j+r)/2\rfloor},\qquad
        \alpha=\sqrt{u^\nu/\sqrt m}.
    \]
    By \eqref{eq:binet} and \eqref{eq:necessary},
    \begin{equation}\label{eq:Z-expansion}
        \begin{aligned}
            Z^2 & =\alpha^2\bigl((1+sw)^2+\epsilon v^2(1-sw)^2\bigr),                             \\
            Z   & =\alpha\left(1+sw+\sum_{k=1}^b\binom{1/2}{k}\epsilon^k v^{2k}\right)+O_K(v^2w).
        \end{aligned}
    \end{equation}
    Indeed, for $0\le w\le u^{-1}$ we have $1+sw\ge1-u^{-1}>0$ and $v^2(1-sw)^2/(1+sw)^2\ll_K v^2$. Thus for all sufficiently large $j$ the radicand is positive and the expansion in $v^2$ is uniform in $w$. Replacing the coefficients of positive powers by their values at $w=0$ costs $O_K(v^2w)$, and the remainder is $O_K(v^{2b+2})=O_K(v^2w)$ since $r\le2bj$.

    Pass to an infinite subsequence on which the vectors $(1,w,v^2,\ldots,v^{2b})$ span a space of least possible dimension over $K$. Choose coordinate projections, including the first, whose restrictions form a basis of the dual of this space. Append $Z$ to the selected coordinates. Use the coordinate forms at both real places of $K$, except for the last form at the embedding for which $u>1$. There we take $Z$ minus the main term in \eqref{eq:Z-expansion}, including the factor $\alpha$, written in the selected coordinates. The coefficients are algebraic. Both systems have full rank since the coefficient of $Z$ in the last form is one. The vector coordinates belong to $\OK$ and all except possibly $Z$ are units. Since the conjugate $Z'$ satisfies $\abs{Z'}\ll_K u^{j+r}$, the product of the ordinary absolute values is $O_K(v^2w u^{j+r})=O_K(u^{-j})$. The normalised product is its square root, since each real place has weight $1/2$. The integral coordinates include $1$, so every finite place contributes one to the height. They are bounded at the first real place and $O_K(u^{(2b+1)j})$ at the second. Thus the absolute multiplicative projective height is $\ll_K u^{(2b+1)j/2}$.

    Schlickewei's Subspace Theorem~\cite[Theorem~2.5]{Bilu2008}, with any exponent strictly between $0$ and $1/(2b+1)$, gives a nonzero $K$-linear relation on an infinite subsequence. A relation omitting $Z$ would lower the dimension of the span on this subsequence, contrary to minimality. All chosen unit coordinates have limits in $K$, so $\lim Z\in K$. Yet $\lim Z=\alpha(1+s\lim w)\notin K$, since the second factor is nonzero and $\Nm_{K/\Q}(\alpha^2)=(-1)^{\nu+1}/m$ is not a rational square.
\end{proof}

\section*{Use of generative AI}
The author did not use AI in the conception of this work or in the research and writing that led to the original draft. Before posting the first version of the preprint online, the author used generative AI extensively to polish the prose and to translate some passages into English, which is not the author's first language.

The author used ChatGPT (GPT-6) both for language editing and for a preliminary check of the mathematical arguments. During this check, ChatGPT proposed the proof of \cref{thm:finite} given in \cref{sec:finiteness}. The author had stated this result as a conjecture in an earlier draft and knew of no proof until then. As the author recalls, the suggestion came only after the discussion turned to the $abc$ conjecture.

The author has carefully reviewed all of ChatGPT's output and takes full responsibility for the contents of this article.

\renewcommand{\bibliofont}{\linespread{0.92}\footnotesize}
\bibliographystyle{alpha}
\bibliography{references}
\end{document}